\documentclass[12pt, reqno]{amsart}
\usepackage{amssymb, mathrsfs}
\usepackage{latexsym}
\usepackage{amsmath}
\usepackage{amsthm}
\usepackage{amsfonts}
\usepackage{dsfont, upgreek}
\usepackage{mathtools}
\usepackage{epsfig}
\usepackage{cite}
\usepackage{amscd}
\usepackage{graphicx}
\usepackage{tikz-cd}
\usepackage{enumitem}
\setlist[enumerate]{itemsep=0.5ex}

\usepackage{stmaryrd}

\usepackage{color}
\usepackage{tikz}
\usetikzlibrary{patterns}

\usepackage[left=1.4in,right=1.4in,top=1.2in,bottom=1.2in]{geometry}

\usepackage{tikz}
\usetikzlibrary{decorations.markings}
\usetikzlibrary{arrows.meta}

\usepackage{extarrows}

\usepackage{adjustbox}
\usepackage{pgfplots}
\usepgfplotslibrary{colormaps}
\usepackage{slashed}

\usepackage[colorlinks=true,linkcolor=blue,citecolor=blue]{hyperref}

\usepackage[colorinlistoftodos,prependcaption,textsize=tiny]{todonotes}  

\usepackage[all,cmtip]{xy}
\theoremstyle{plain}
\newtheorem{theorem}{Theorem}[section]
\newtheorem{proposition}[theorem]{Proposition}
\newtheorem{lemma}[theorem]{Lemma}

\theoremstyle{definition} 
\newtheorem{definition}[theorem]{Definition}

\newtheorem*{claim*}{Claim}

\theoremstyle{remark}

\numberwithin{equation}{section}

\newcommand{\Sc}{\mathrm{Sc}}

\newcommand{\R}{\mathbb{R}}

\newcommand{\sph}{\mathbb{S}}

\newcommand{\interior}[1]{%
	{\kern0pt#1}^{\mathrm{\,o}}%
}

\makeatletter
\let\save@mathaccent\mathaccent
\newcommand*\if@single[3]{%
	\setbox0\hbox{${\mathaccent"0362{#1}}^H$}%
	\setbox2\hbox{${\mathaccent"0362{\kern0pt#1}}^H$}%
	\ifdim\ht0=\ht2 #3\else #2\fi
}
\newcommand*\rel@kern[1]{\kern#1\dimexpr\macc@kerna}
\newcommand*\wideaccent[2]{\@ifnextchar^{{\wide@accent{#1}{#2}{0}}}{\wide@accent{#1}{#2}{1}}}
\newcommand*\wide@accent[3]{\if@single{#2}{\wide@accent@{#1}{#2}{#3}{1}}{\wide@accent@{#1}{#2}{#3}{2}}}
\newcommand*\wide@accent@[4]{%
	\begingroup
	\def\mathaccent##1##2{%
		\let\mathaccent\save@mathaccent
		\if#42 \let\macc@nucleus\first@char \fi
		\setbox\z@\hbox{$\macc@style{\macc@nucleus}_{}$}%
		\setbox\tw@\hbox{$\macc@style{\macc@nucleus}{}_{}$}%
		\dimen@\wd\tw@
		\advance\dimen@-\wd\z@
		\divide\dimen@ 3
		\@tempdima\wd\tw@
		\advance\@tempdima-\scriptspace
		\divide\@tempdima 10
		\advance\dimen@-\@tempdima
		\ifdim\dimen@>\z@ \dimen@0pt\fi
		\rel@kern{0.6}\kern-\dimen@
		\if#41
		#1{\rel@kern{-0.6}\kern\dimen@\macc@nucleus\rel@kern{0.4}\kern\dimen@}%
		\advance\dimen@0.4\dimexpr\macc@kerna
		\let\final@kern#3%
		\ifdim\dimen@<\z@ \let\final@kern1\fi
		\if\final@kern1 \kern-\dimen@\fi
		\else
		#1{\rel@kern{-0.6}\kern\dimen@#2}%
		\fi
	}%
	\macc@depth\@ne
	\let\math@bgroup\@empty \let\math@egroup\macc@set@skewchar
	\mathsurround\z@ \frozen@everymath{\mathgroup\macc@group\relax}%
	\macc@set@skewchar\relax
	\let\mathaccentV\macc@nested@a
	\if#41
	\macc@nested@a\relax111{#2}%
	\else
	\def\gobble@till@marker##1\endmarker{}%
	\futurelet\first@char\gobble@till@marker#2\endmarker
	\ifcat\noexpand\first@char A\else
	\def\first@char{}%
	\fi
	\macc@nested@a\relax111{\first@char}%
	\fi
	\endgroup
}
\makeatother

\newcommand\overbar{\wideaccent\overline}

\makeatletter
\newcommand*{\transpose}{%
	{\mathpalette\@transpose{}}%
}
\newcommand*{\@transpose}[2]{%
	\raisebox{\depth}{$\m@th#1\intercal$}%
}
\makeatother

\begin{document}
	\title[Scalar curvature near horn singularities]{Scalar curvature near horn singularities}

\author{Changliang Wang}
\address[Changliang Wang]{School of Mathematical Sciences and Institute for Advanced Study,
Key Laboratory of Intelligent Computing and Applications (Ministry of Education),
Tongji University, Shanghai 200092, China}
\email{wangchl@tongji.edu.cn}
\thanks{}
\author{Jinmin Wang}
\address[Jinmin Wang]{Institute of Mathematics, Chinese Academy of Sciences}
\email{jinmin@amss.ac.cn}
\thanks{Jinmin Wang is partially supported by NSFC 12501169.}

\begin{abstract}
Let $g_b=dr^2+r^{2b}h$ for small $r$ be the $r^b$-horn $n$-dimensional Riemannian metric. For $2/n<b<1$, we prove that any metric, $C^0$-equivalent to $g_b$ locally near the singular point, cannot have nonnegative scalar curvature. 
\end{abstract}
\maketitle

\section{Introduction}
The motivation for this paper comes from the positive mass theorem.
The remarkable positive mass theorem (PMT) states that an asymptotically flat manifold with
nonnegative scalar curvature has nonnegative ADM mass. Schoen and Yau
\cite{SchoenYauPMT} first proved the theorem in dimension three
using minimal surfaces, and Witten \cite{WittenPMT} later gave
a proof using Dirac operators.

To what extent does the positive mass theorem hold in the presence
of singularities?  The spatial Schwarzschild metric of
negative mass is scalar flat and asymptotically flat, but it has one isolate point singularity. In dimension $n\geq3$, the Schwarzschild metric is given by
\[
g_{\mathrm{Sch}}=(1-\rho^{2-n})^{\frac{4}{n-2}}
\big(d\rho^2+\rho^2g_{\sph^{n-1}}\big),\qquad \rho>1,
\]
Near the singular point $\rho=1$, after reparameterization, $g_{\mathrm{Sch}}$ is asymptotic to the $r^b$-horn metric
$$g_b=dr^2+r^{2b}g_{\sph^{n-1}},\qquad r>0,~b=\frac 2 n.$$
A simple modification also gives examples that for every $0<b<2/n$, there exists an asymptotically flat metric on $\R^n$ with an isolate asymptotically horn singularity, negative mass at infinity, and positive scalar curvature.

In general, does the positive mass theorem hold for asymptotically flat manifolds with isolate asymptotically $r^b$-horn singular points? For $b\geq1$, the answer is, in principle, affirmative. In the conical case $b=1$, the positive mass theorem in the spin setting follows from Dai--Sun--Wang \cite{DSWspin,DSWcone} and Jovanovic--Wang \cite{JovanovicWang}. If the cross section is the sphere, then the conical metric is an $L^\infty$-metric. In this case, the positive mass theorem follows from Li--Mantoulidis
\cite{LiMantoulidis} in dimension three, Wang--Xie \cite{WWXTori} in the spin setting, and Khuri--Wang--Wang \cite{KWWMass}. For $b>1$, Dai--Sun--Wang \cite{DSWspin} proved that in the spin setting, if the scalar curvature is non-negative, then the mass is strictly positive.  

In dimension three, for $2/3<b<1$, Miao's mass-capacity inequalities imply the positive mass theorem
\cite[Theorem~2.1 and Remark~2.2]{MiaoCapacity}. This also follows from the zero area singularity theory of Bray--Jauregui \cite{BrayJauregui} and Robbins \cite{RobbinsZAS}.

Our original motivation was to study the positive mass theorem in
the remaining range $2/n<b<1$ for general $n$. However, astonishingly, we found that the obstruction is already local. If modeled by the $r^b$-horn with $2/n<b<1$, a Riemannian metric cannot even have non-negative scalar curvature locally. We require only $C^0$-equivalent to the horn metric, perhaps the weakest and most natural notation for comparison to the model.
\begin{definition}\label{def:C0eq}
	Let $(V,\bar g)$ be a Riemannian manifold, not necessarily complete. We say a Riemannian metric $g$ on $V$ is $C^0$-equivalent to $\bar g$, if there exists $\Lambda>0$ such that
	$$\Lambda^{-1} \bar g\leq g\leq \Lambda \bar g.$$
\end{definition}

The main result of this paper is as follows.
\begin{theorem}\label{thm:main}
	Let $U\subset\R^{n-1}$ be an open set and $h$ a Riemannian metric on $U$. Let $$g_b=dr^2+r^{2b}h$$
	be the horn metric on $(0,\varepsilon)\times U$. Suppose that 
	$$2/n<b<1.$$
	Then there is no metric on $(0,\varepsilon)\times U$ that is $C^0$-equivalent to $g_b$ and has non-negative scalar curvature.
\end{theorem}

For the model metric, one has
\[
\Sc(g_b)=r^{-2b}\Sc(h)+(n-1)b(2-nb)r^{-2}.
\]
For $2/n<b<1$ the second term is negative and dominates quadratically as $r\to0$. In fact, we prove a stronger result that the scalar curvature of a metric $C^0$-equivalent to $r^b$-horn metric has to blow up like $-r^{-2}$, which we make precise in Theorem \ref{thm:quadratic}. We would like to emphasize that Theorem \ref{thm:main} is completely a local result. It imposes no assumption on the topology and no condition on the metric away from the singular point.

We summarize the positive mass theorem for $\R^n$ with isolate asymptotically $r^b$-horn singular points by the following table.
\begin{center}
	\small
	\renewcommand{\arraystretch}{1.35}
	\setlength{\tabcolsep}{4pt}
	\begin{tabular*}{\linewidth}{@{\extracolsep{\fill}}ccc@{}}
		\hline
		Range of $b$ &  Does a $\Sc\geq0$ metric exist? & Does the PMT hold? \\
		\hline
		$b\geq1$ & Yes & Yes\\
		$2/n<b<1$  & No & Vacuous\\
		$0<b\leq 2/n$ & Yes & No\\
		\hline
	\end{tabular*}
\end{center}

Our proof uses a conformal blow up. We first construct a smooth function near the horn tip with a prescribed blow up rate. Assuming the scalar curvature lower bound, we show that the weighted scalar curvature with scale $\mu>\frac{n-1}{n}$ after conformal change is uniformly positive. However, after conformal blow up, the new manifold contains arbitrarily large cube. The contradiction follows from a cube inequality for weighted scalar curvature.

The method of conformal blow up dates back
to Schoen’s solution of the Yamabe problem \cite{Schoen-Yamabe-problem} and has become a very powerful tool in the study of scalar curvature.
Recent applications include the study of Schoen's conjecture for $L^\infty$-metric  \cite{LiMantoulidis,ChuLeeZhu24,WangXie24, DWWW} and the positive mass theorem \cite{BiHaoHeShiZhu26, DSWcone, TV2023}. In a breakthrough, Brendle–Wang \cite{BrendleWang} improved this method by using weighted scalar curvature and proved the positive mass theorem for all dimensions. Here, for a metric $g$, scale $\mu$ and weight function $f$, the weighted scalar curvature is defined as
$$\Sc_{\mu,f}(g)=\Sc(g)-2\Delta f-\mu|df|^2.$$
For $\mu=1$, this is the curvature term in Perelman's weighted
Lichnerowicz formula \cite[Remark~1.3]{PerelmanEntropy}. See also \cite{ZhouZhuWeighted,Deng}. Brendle–Wang \cite{BrendleWang} uses the scale $\mu=\frac{n+1}{n+2}$. Pushing forward this technique, Wang--Wang--Xie \cite{WWXTori}, Khuri--Wang--Wang \cite{KWWMass}, and Bi--Zhu \cite{BiZhuDescent} showed that $\mu>\frac{n-1}{n}$ suffices for conformal blow up, and proved the Schoen conjecture and the positive mass theorem with an presence of singularities  with codimension at least $3-2n^{-1}$. 

We would like to emphasize the connection with the above works and our result Theorem \ref{thm:main} for horn singularities. While Schoen's conjecture on $L^\infty$-metrics concerns singular submanifolds of
codimension at least three \cite[Conjecture~1.5]{LiMantoulidis}, the above results allows the conformal blow up of a singularity with codimension below three, with critical bound $3-2n^{-1}$. The fractional codimension $3-2n^{-1}$ seems to be very technical, but for a horn, this critical codimension exactly corresponds to the critical power $2n^{-1}$. Roughly speaking, for a set $S$ inside $(M^n,g)$, we say that $S$ has dimension $n-k$, or codimension $k$, if
$$\operatorname{Vol}_g(N_\delta(S))\asymp \delta^{k},$$
where $N_\delta(S)$ denotes the $\delta$-neighborhood of $S$. Under this definition, the $r^b$-horn tip satisfies
$$\operatorname{Vol}_{g_b}\big(\{r<\delta\}\big)\asymp \delta^{b(n-1)+1}=\delta^{1+bn-b},$$
and has codimension $1+bn-b$.
In this sense, the isolate horn point has positive dimension, and moreover
$$1+bn-b>3-2n^{-1}\iff b>2n^{-1}.$$

In our setting, after conformal blow up, the conclusion follows from a cube inequality for weighted scalar curvature.  Gromov \cite{Gromovfourlectures} proposed the cube inequality that if a cube has uniformly positive scalar curvature, then the distance of opposite faces satisfies an inequality.  In particular, the inequality gives an upper bound on
the smallest of those distances. Gromov proved the inequality for low dimensions using $\mu$-bubbles, and later Wang--Xie--Yu \cite{WXYCube} proved it in all dimensions using Dirac operators. Very recently, Bi \cite{BiCube} proved the cube inequality under positive weighted scalar curvature using dimension reduction and $\mu$-bubbles. In Theorem \ref{thm:weightedCube}, we give a much shorter proof using Dirac operators in the spin setting. Since the problem in Theorem \ref{thm:main} is local, the cube we work on is automatically spin. 

The paper is organized as follows. In Section \ref{sec:harmonic}, we construct a smooth function with prescribed blow up order as the blow up function. In Section \ref{sec:cube}, we prove the cube inequality for weighted scalar curvature. In Section \ref{sec:proof}, we finish the proof of Theorem \ref{thm:main}.

\subsection*{Acknowledgement} The authors would like to thank Jintian Zhu and Pengzi Miao for helpful discussions.

\subsection*{AI declaration} The mathematical ideas, theorem formulations, proofs, and writing in this manuscript were developed entirely by the authors. The authors used GPT to assist with symbolic computations and language editing. The authors independently verified all computational outputs and take full responsibility for this manuscript.

\section{Solving a Poisson equation on horns}\label{sec:harmonic}
In this section, we construct a smooth function on horn metrics by solving a Poisson equation. This function will serve as the blow up function in the proof of Theorem \ref{thm:main}.

The goal of this section is as follows.
\begin{proposition}\label{prop:blowupFunction}
	Suppose that $2n^{-1}<b<1$.
	Let $(N^{n-1},h)$ be a closed Riemannian manifold, and $g_b=dr^2+r^{2b}h$ the horn metric on $(0,\varepsilon)\times N$. Let $g$ be a Riemannian metric on $(0,\varepsilon)\times N$ that is $C^0$-equivalent to $g_b$. Then for any  $$1-b(n-1)<\tau<0,$$ there exists a smooth function $u\in C^\infty((0,\varepsilon)\times N)$ such that 	near $r=0$
	$$-\Delta_g u\asymp r^{\tau-2},~u\asymp r^{\tau}.$$
\end{proposition}

For the model metric, the Laplacian is given by
\begin{equation}
	-\Delta_{g_b} f=-r^{-b(n-1)}\partial_r\big(r^{b(n-1)}\partial_r f\big)
\end{equation}
for radial functions. In particular, the function $r^{1-b(n-1)}$ is a positive harmonic function, which is understood as the Green function with respect to the horn point. Furthermore, the function $r^{\tau}$ satisfies
$$-\Delta_{g_b} r^\tau=\tau(1-b(n-1)-\tau)\cdot r^{\tau-2}.$$
The condition for $\tau$ guarantees that the coefficient is positive. Proposition \ref{prop:blowupFunction} is to find such functions for metrics $C^0$-equivalent to $g_b$.

\subsection{From horn to cylinder}

To apply classical analysis tools on heat kernels, we consider a conformal deformation from the horn to a cylinder. Given the horn metric $g_b=dr^2+r^{2b}h$, we set
$$t:=\frac{r^{1-b}}{1-b},$$
and then
$$ dr=r^b dt.$$
Under this change of coordinates, $g_b$ is conformal to the product metric $\overbar k$ on the cylinder:
$$r^{-2b}g_b=dt^2+h=:\overbar k.$$
Therefore, we define $k=r^{-2b}g$, and so by Definition \ref{def:C0eq}, $\Lambda^{-1}\overbar k\leq k\leq\Lambda\overbar k$. The conformal change gives
\begin{equation}
	\mathcal L :=-r^{2b}\Delta_g=-r^{-b(n-2)}\operatorname{div}_k(r^{b(n-2)}\nabla_k).
\end{equation}

Now we using the new coordinates on the cylinder and write
$$\alpha=\frac{b(n-2)}{1-b},~p=-\frac{\tau}{1-b}.$$
Proposition \ref{prop:blowupFunction} is equivalent to the following.
\begin{proposition}\label{prop:cylinder}
		Suppose that $\alpha>2$.
	Let $(N^{n-1},h)$ be a closed Riemannian manifold, and $\overbar k=dt^2+h$ the horn metric on $(0,\delta)\times N$. Let $k$ be a Riemannian metric on $(0,\delta)\times N$ that is $C^0$-equivalent to $\overbar k$. Then for any  $$0<p<\alpha-1,$$ there exists a smooth function $v\in C^\infty((0,\delta)\times N)$ such that near $t=0$,
	$$\mathcal L v\asymp t^{-p-2},~v\asymp t^{-p},$$
	where
	$$\mathcal Lv=-t^{-\alpha}\operatorname{div}_k(t^\alpha\nabla_k v).$$
\end{proposition}

\subsection{Doubling property and Poincar\'e inequality on model cylinder}
 Let us write $M=(0,\delta)\times N$ for short. The operator $\mathcal L$ on $(M,k)$ is the Laplacian with respect to the measure $d\mu=t^\alpha d\operatorname{vol}_k$ on $M$.
 More precisely, consider the Dirichlet energy
\begin{equation}
	\mathcal E(w,w)=\int_M |\nabla_k w|^2_kd\mu,\qquad\forall \textup{ Lipschitz function $w$ on $M$.}
\end{equation}
Then
\begin{equation}
	\mathcal E(w,\phi)=\int_M(\mathcal Lw)\phi~d\mu,~\forall \textup{ test function }\phi\in C_c^\infty((0,\delta)\times N).
\end{equation}
We denote the metric completion of $(M, d_k)$ by $X$. Because $d_k$ is bi-Lipschitz equivalent to the product distance on $M$, $X=[0, \delta] \times N$. We still use $d_k$ to denote the distance on $X$ and set $\mu(\partial X)=0$. Note that Lipschitz functions on $M$ extend uniquely to $X$.
The Neumann weighted Laplacian $\mathcal L$ is defined as the Friedrichs extension, starting from the space of Lipschitz functions on $X$.

 Using the function $F(t,x)=t^{-p-2}$, we construct the desired function $v$ in Proposition \ref{prop:cylinder} by averaging its heat equation solution. A key step is to estimate both the upper bound and the lower bound of the heat kernel of $\mathcal L$.

The heat kernel estimate follows from the classical works of Moser, Grigor${}^\prime$yan \cite{Grigoryan}, Saloff-Coste \cite{SaloffCoste}, and Strum \cite{Sturm}. Using the terminology in \cite{Sturm}, the heat kernel estimate holds if the following conditions are satisfied:
$$\textup{(Ia) Completeness property. (Ib) Doubling property. (Ic) Weak Poincar\'e inequality.}$$

The condition (Ia) requires that every closed ball in $X$ is complete with respect to the intrinsic distance $\rho$ defined in \cite[(1.1)]{Sturm}. In our setting, $\rho=d_k$ on $X$. Indeed, since the adissibility condition in \cite[(1.1)]{Sturm} is  $d\Gamma(w, w) = |\nabla_k w|^2_k d\mu \leq d\mu$, every admissible function is $1$-Lipschitz on $M$, so is on $X$ by continuity. This gives $\rho \leq d_k$. Conversely, the distance function $d_k(\cdot, z)$ is clearly admissible for every $z \in X$, which gives $\rho \geq d_k$. Thus, (Ia) directly follows from the compactness of $X$.   
It suffices to prove the doubling property and the weak Poincar\'e inequality on $(M,k)$.
\begin{lemma}\label{lemma:DP+WP}
	Write $M=(0,\delta)\times N$, $\overbar k=dt^2+h$. Let $k$ be a metric on $M$ that is $C^0$-equivalent to $\overbar k$. Define $d\mu=t^\alpha d\operatorname{vol}_{k}$ for $\alpha>2$. Then the doubling property and the weak Poincar\'e inequality hold for $(M,k)$:
\begin{enumerate}
	\item (Doubling property)\\
	There is a doubling constant $D>0$ such that
	\begin{equation}
		\mu(B_{2\rho}(z))\leq D\mu(B_\rho^k(z))
	\end{equation}
	for any $z\in M$ and $\rho>0$.
	\item (Weak Poincar\'e inequality)\\
	There is a Poincar\'e constant $C_P>0$ and some constant $K>0$ such that
	\begin{equation}
		\inf_{a\in\R}\int_{B_{\rho}(z)}|w-a|^2d\mu\leq C_P\cdot \rho^2\int_{B_{K\rho}(z)}|\nabla_k w|^2_kd\mu
	\end{equation}
	for any Lipschitz function $w$ over $M$, any $z\in M$, and $\rho>0$.
\end{enumerate}
	Here $B_\rho(z)$ denotes the ball in $(M,k)$ with center $z=(t,x)$ and radius $\rho$.
\end{lemma}

Write $d\overbar\mu=t^\alpha d\operatorname{vol}_{\overbar k}$ as the measure on the model cylinder $(M,\overbar k)$. Since $k$ and $\overbar k$ are $C^0$-equivalent as in Definition \ref{def:C0eq}, for $(M,k)$ and $(M,\overbar k)$, the balls are comparable, the space of Lipschitz functions are the same, and the Lipschitz norm are equivalent. Therefore,  doubling property and the weak Poincar\'e inequality for $(M,k)$ and $(M,\overbar k)$ are equivalent. Hence, it suffices to verify both properties in Lemma \ref{lemma:DP+WP} for the model cylinder $(M,\overbar k)$, where 
$$d\overbar \mu=t^\alpha d\operatorname{vol}_{\overbar k}=t^\alpha dtd\operatorname{vol}_h.$$

Now for the model cylinder, the proof of Lemma \ref{lemma:DP+WP} is deduced from the estimates on the interval $[0,\delta]$ with respect to the measure $t^\alpha dt$, namely $N=\{{\rm pt}\}$. We first prove this simple case
\begin{proof}[Proof of Lemma \ref{lemma:DP+WP} with $N=\{{\rm pt}\}$]\ 
	
	\noindent(\emph{Doubling property}). 	
	
	Let $I=[c,d]$ be an interval inside $[0,\delta]$. Recall that $\alpha>2$, but we prove the doubling property under a weaker assumption $\alpha>-1$, which will be used later.

    We first estimate the local volume.
	\begin{claim*}
		Suppose that $\alpha>-1$. Then
		\begin{equation}\label{eq:localVol}
			\int_c^dt^\alpha dt\asymp (d-c)d^\alpha.
		\end{equation}
	\end{claim*}
	By direct computation,
	\begin{align*}
		\int_c^d t^\alpha dt=&~\frac{1}{1+\alpha}(d^{1+\alpha}-c^{1+\alpha})=\frac{1}{1+\alpha}d^\alpha(d-\big(\frac{c}{d}\big)^\alpha c)\\
		=&~\frac{1}{1+\alpha}d^\alpha(d-c)\cdot\frac{1-(\frac c d)^{\alpha+1}}{1-\frac{c}{d}}.
	\end{align*}
	The quotient $\frac c d$ lies in $[0,1)$, and the function $x\mapsto \frac{1-x^{\alpha +1}}{1-x}$ is continuous on $[0,1)$ and extends continuously to $x=1$ with value $\alpha+1$ as $\alpha>-1$. Thus $x\mapsto \frac{1-x^{\alpha +1}}{1-x}$ is uniformly bounded and bounded away from $0$ on $[0,1)$. This finishes the proof of the claim.
	
	Now we consider the interval $I_\rho(t_0)=[t_0-\rho,t_0+\rho]\cap[0,\delta]$ for any center $t_0\in[0,\delta]$ and $\rho>0$. Without loss of generality, we assume that $\rho\leq\delta/10$. If $\alpha>-1$, then we have
	$$\frac{~\displaystyle \int_{I_{2\rho}(t_0)}t^\alpha dt~}{\displaystyle \int_{I_{\rho}(t_0)}t^\alpha dt}\asymp
	\frac{(t_0+2\rho)^{\alpha}}{(t_0+\rho)^\alpha}.
	$$
	Since $t_0+\rho\leq t_0+2\rho\leq 2(t_0+\rho)$, this finishes the proof of the doubling property.
	
	\medskip
	
\noindent	(\emph{Weak Poincar\'e inequality}).	
	Let $w$ be a Lipschitz function on $[0,\delta]$ and $I=[c,d]\subset[0,\delta]$ an interval. Denote by $\overbar w$ its average with respect to the measure $t^\alpha dt$:
	\begin{equation}
		\overbar w=\Big(\int_I t^\alpha dt\Big)^{-1}\cdot \int_I w(t)~t^\alpha dt.
	\end{equation}
	
Since $\overbar w$ minimizes the least square, we have
$$\int_I|w-\overbar w|^2~t^\alpha dt\leq\int_I|w-w(d)|^2~t^\alpha dt=		
\int_I\Big|\int_t^d w'(s)ds\Big|^2~t^\alpha dt.$$
By the Cauchy--Schwarz inequality,
$$\int_I\Big|\int_t^d w'(s)ds\Big|^2~t^\alpha dt\leq
\int_I(d-c)\int_t^d|w'(s)|^2ds\cdot t^\alpha dt.
$$
Reverse the order of the integral and use $t^\alpha\leq s^\alpha$ when $t\leq s$, we obtain
$$\int_I\int_t^d|w'(s)|^2ds\cdot t^\alpha dt=
\int_I|w'(s)|^2\int_a^s t^\alpha ~dt~ds\leq (d-c)\int_I|w'(s)|^2s^\alpha~ds.
$$
To summarize, we obtain that
\begin{equation}
	\int_I|w-\overbar w|^2~t^\alpha dt\leq (d-c)^2\int_I|w'(s)|^2~s^\alpha ds.
\end{equation}
This finishes the proof of the Poincar\'e inequality.
\end{proof}

\begin{proof}[Proof of Lemma \ref{lemma:DP+WP}, general case.] As discussed after Lemma \ref{lemma:DP+WP}, it suffices to verify the two properties for $\overbar k$ with $d\overbar \mu=t^\alpha dtd\operatorname{vol}_h$.

\medskip
	
	\noindent (\emph{Doubling property}). 
	Since $(N,h)$ is a closed manifold, $(N,h)$ automatically satisfies the doubling property. Thus the doubling property for $(M,\overbar k)$ clearly holds by the proof of Lemma \ref{lemma:DP+WP} with $N=\{{\rm pt}\}$.
	
	\medskip
	
	\noindent(\emph{Weak Poincar\'e inequality}).
	For any Lipschitz function $w$ on $(M,\overbar k)$, we have
	$$|\nabla_{\overbar k} w|^2_{\overbar k}d\overbar\mu=(|\partial_t w|^2+|\nabla_h w|_h^2)~t^\alpha dtd\operatorname{vol}_h.$$
	It suffices to prove the weak Poincar\'e inequality on the cube 
	$$Q_\rho=I_\rho\times B_\rho^h,\qquad\textup{ where }I_\rho=[t_0-\rho,t_0+\rho]\cap [0,\delta],~B_\rho^h=B_\rho^h(x_0)\subset N$$
	for any $(t_0,x_0)\in [0,\delta]\times N$ and any $\rho\leq \delta/10$. Similarly, since $(N,h)$ is a closed Riemannian manifold, the Poincar\'e inequality holds uniformly on $(N,h)$. More precisely, given a Lipschitz function $w$ on $Q_\rho$, denote its $B_\rho^h$-average as
	$$\overbar w(t)=\frac{1}{\operatorname{vol}_h(B_\rho^h)}\int_{B_\rho^h} w(t,x)d\operatorname{vol}_h(x).$$
	Then the Poincar\'e inequality on $(N,h)$ gives
	\begin{equation}
\begin{split}
			&\int_{Q_\rho}|w-\overbar w|^2d\overbar\mu=  \int_{I_\rho}\int_{B_\rho^h}|w(t,x)-\overbar w(t)|^2d\operatorname{vol}_h(x)\cdot t^\alpha dt\\
			\leq&~C\rho^2\cdot \int_{I_\rho}\int_{B_\rho^h}|\nabla_hw(t,x)|^2_hd\operatorname{vol}_h(x)\cdot t^\alpha dt
			=C\rho^2\cdot \int_{Q_\rho}|\nabla_hw|^2_hd\overbar\mu.
\end{split}
	\end{equation}
	Therefore, if we denote
	$$\overline{\overline{w}}=\frac{1}{\operatorname{vol}_{t^\alpha dt}(I_\rho)}\int_{I_\rho}\overbar w(t)t^\alpha dt=\frac{1}{\overbar\mu(Q_\rho)}\int_{Q_\rho}w(t,x)d\overbar\mu(t,x)$$
	as the $I_\rho$-average of $\overbar w$, which is equal to the $Q_\rho$-average of $w$,	then the triangle inequality gives
	\begin{equation}
	\begin{split}
		\int_{Q_\rho}|w-\overline{\overline{w}}|^2d\overbar\mu\leq&~ 2\int_{Q_\rho}(|w-\overbar w|^2+|\overline{\overline{w}}-\overbar w|^2)d\overbar\mu\\
		\leq&~2C\rho^2\cdot \int_{Q_\rho}|\nabla_hw|^2_hd\overbar\mu+
		2\operatorname{vol}_h(B_\rho^h)\cdot \int_{I_\rho}|\overline{\overline{w}}-\overbar w(t)|^2~t^\alpha dt\\
		\leq&~2C\rho^2\cdot \int_{Q_\rho}|\nabla_hw|^2_hd\overbar\mu+
		2\operatorname{vol}_h(B_\rho^h)\cdot 4\rho^2\int_{I_\rho}|\overbar w'(t)|^2~t^\alpha dt.
	\end{split}	
	\end{equation}
	By definition and the Cauchy--Schwarz inequality
	\begin{align*}
		\operatorname{vol}_h(B_\rho^h)\int_{I_\rho}|\overbar w'(t)|^2~t^\alpha dt=&~\frac{1}{\operatorname{vol}_h(B_\rho^h)}\int_{I_\rho}\Big|\int_{B_\rho^h}\frac{\partial w}{\partial t}d\operatorname{vol}_h\Big|^2~t^\alpha dt\\
		\leq&~\int_{Q_\rho}|\partial_tw|^2d\overbar\mu.
	\end{align*}
	Therefore,
	\begin{equation}
		\int_{Q_\rho}|w-\overline{\overline{w}}|^2d\overbar\mu\leq (2C+8)\rho^2\int_{Q_\rho}(|\partial_t w|^2+|\nabla_h w|_h^2)~d\overbar\mu.
	\end{equation}
	This finishes the proof.
\end{proof}

\subsection{Weighted heat kernel on cylinder}
In this subsection, we use the heat kernel on $((0,\delta)\times N,k)$ with respect to $d\mu$ to construct the desired function in Proposition \ref{prop:cylinder}.
\begin{proof}[Proof of Proposition \ref{prop:cylinder}]
	Write for short $M=(0,\delta)\times N$ and $d\mu=t^\alpha d\operatorname{vol}_k$.
	Let $\mathcal L$ be the Neumann Laplacian constructed from the energy
	\begin{equation}
		\mathcal E(w,w)=\int_M |\nabla_k w|^2_kd\mu,\qquad\forall \textup{ Lipschitz function $w$ on $M$.}
	\end{equation}
	Denote $\mathcal P_s=e^{-s\mathcal L}$ the heat operator associated to $\mathcal L$, and $p_s(z,z')$ the heat kernel. We have verified the doubling property and the weak Poincar\'e inequality on $(M,k,\mu)$ in Lemma \ref{lemma:DP+WP}. These gives a uniform parabolic Harnack inequality on $(M,k,\mu)$ by \cite[Theorem 3.5]{Sturm}. Furthermore, it follows from \cite[Corollary 4.2]{Sturm} and \cite[Corollary 4.10]{Sturm} that a uniform Gaussian estimate for heat kernel holds on $M$. More precisely, there exist positive numbers $c_1,C_1,c_2,C_2$ such that
	\begin{equation*}
	 \frac{C_1}{\mu(B_{\sqrt s}(z))}\exp\big(-c_1\frac{d(z,z')^2}{s}\big)\leq	p_s(z,z')\leq \frac{C_2}{\mu(B_{\sqrt s}(z))}\exp\big(-c_2\frac{d(z,z')^2}{s}\big).
	\end{equation*}

\begin{claim*}
	Given $0<p<\alpha-1$, we set $F(t,x)=t^{-p-2}$. Its heat evolution 
	$$\mathcal P_sF(z)\coloneqq \int_{M}p_s(z,z')F(z')d\mu(z')$$ satisfies
	\begin{equation}\label{eq:PsF}
		\mathcal P_sF(t,x)\asymp (t+\sqrt s)^{-p-2}
	\end{equation}
	uniformly for $s\in(0,\delta^2]$.
\end{claim*}

In general, $F\notin L^2(M,d\mu)$. But since $p<\alpha-1$, we have $\alpha-p-2>-1$ and
$$\int_MF d\mu\asymp\int_0^\delta t^{-p-2}\cdot t^\alpha dt<\infty.$$
Hence $F\in L^1(M,d\mu)$, so the heat evolution is well-defined.

For any ball of radius $\rho$, since $\alpha-p-2>-1$, by \eqref{eq:localVol}, we have
\begin{equation}
	\frac{1}{\mu(B_\rho(t,x))}\int_{B_\rho(t,x)}F~d\mu\asymp \frac{\rho(t+\rho)^{\alpha-p-2}\cdot \rho^{n-1}}{\rho(t+\rho)^{\alpha}\cdot \rho^{n-1}}=(t+\rho)^{-p-2}.
\end{equation}
Therefore, we have the following lower bound estimate:
\begin{align*}
	\mathcal P_sF(t,x)=&~\int_Mp_s(z,z')F(z')~d\mu(z')\geq \int_{B_{\sqrt s}(z)}p_s(z,z')F(z')~d\mu(z')\\
	\geq&~C_1e^{-c_1}\frac{1}{\mu(B_{\sqrt s}(z))}\int_{B_{\sqrt s}(z)}F~d\mu\\
	\geq&~c(t+\sqrt s)^{-p-2},
\end{align*}
for some $c>0$ uniformly in $s$.

For the upper bound estimate, we decompose
$$M=B_{\sqrt s}(z)\cup\Big(\bigcup_{j\geq 0}B_{2^{j+1}\sqrt s}(z)\setminus B_{2^{j}\sqrt s}(z)\Big).$$
Note that $Fd\mu=t^{\alpha-p-2}d\operatorname{vol}_k$, where $\alpha-p-2>-1$. Thus by the proof of Lemma \ref{lemma:DP+WP}, the measure $Fd\mu$ also has the doubling property:
\begin{equation}
	\int_{B_{2\rho}(z)}Fd\mu\leq D_F\cdot \int_{B_{\rho}(z)}Fd\mu.
\end{equation}

Now according to the dyadic decomposition, we have
$$\mathcal P_sF(t,x)=\int_{B_{\sqrt s}(z)}p_s(z,z')F(z')d\mu(z')+\sum_{j=0}^\infty\int_{B_{2^{j+1}\sqrt s}(z)\setminus B_{2^{j}\sqrt s}(z)}p_s(z,z')F(z')d\mu(z').$$
When $z'\in B_{2^{j+1}\sqrt s}(z)\setminus B_{2^{j}\sqrt s}(z)$, we have $d(z,z')\geq 2^j\sqrt s$. By the heat kernel upper bound estimate,
$$\int_{B_{2^{j+1}\sqrt s}(z)\setminus B_{2^{j}\sqrt s}(z)}p_s(z,z')F(z')d\mu(z')\leq
\frac{C_2}{\mu(B_{\sqrt s}(z))}\exp(-4^jc_2)\int_{B_{2^{j+1}\sqrt s}(z)}Fd\mu.
$$
By induction, the doubling property for $Fd\mu$ gives
$$\int_{B_{2^{j+1}\sqrt s}(z)}Fd\mu\leq (D_f)^{j+1}\int_{B_{\sqrt s}(z)}Fd\mu.$$
To summarize, we obtain
\begin{align*}
	\mathcal P_sF(t,x)\leq &~C_2\Big(1+\sum_{j=0}^\infty \exp(-4^jc_2)(D_f)^{j+1}\Big)\frac{1}{\mu(B_{\sqrt s}(z))}\int_{B_{\sqrt s}(z)}F~d\mu\\
	\leq&~C(t+\sqrt s)^{-p-2}.
\end{align*}
This finishes the proof of \eqref{eq:PsF}.

Recall that $t\in(0,\delta)$. Now we are ready to define
\begin{equation}
	v=\int_0^{\delta^2}\mathcal P_sFds\in C^\infty(M).
\end{equation}
By \eqref{eq:PsF}, we have
\begin{align*}
	v(t,x)\asymp&~\int_0^{\delta^2}(t+\sqrt s)^{-p-2}ds\asymp \int_0^{\delta^2}(t^2+s)^{-1-p/2} ds\\
	=&\frac{2}{p}\Big(t^{-p}-(t^2+\delta^2)^{-p/2}\Big)=\frac 2 pt^{-p}\Big(1-\big(1+\frac{\delta^2}{t^2}\big)^{-p/2}\Big).
\end{align*}
Since $0< t<\delta$ and $p>0$, we have
$$1-\frac{1}{2^{p/2}}\leq 1-\big(1+\frac{\delta^2}{t^2}\big)^{-p/2}\leq 1.$$
Therefore, 
\begin{equation}
	v(t,x)\asymp t^{-p}.
\end{equation}

Note that $e^{-s\mathcal L}F=\mathcal P_sF$ satisfies the heat equation. Therefore,
\begin{align*}
	\mathcal Lv=&~\int_0^{\delta^2}\mathcal Le^{-s\mathcal L}F~ds=-\int_0^{\delta^2}\frac{\partial}{\partial s}e^{-s\mathcal L}F~ds\\
	=&~F-e^{-\delta^2\mathcal L}F.
\end{align*}
Recall that $F(t,x)=t^{-p-2}$. By \eqref{eq:PsF}, taking $s=\delta^2$, we have
$$e^{-\delta^2\mathcal L}F(t,x)\asymp (t+\delta)^{-p-2}\asymp 1,$$
since $\delta\leq t+\delta\leq 2\delta$. Therefore near $t=0$,
$$\mathcal Lv=F-e^{-\delta^2\mathcal L}F\asymp t^{-p-2}.$$
This finishes the proof.
\end{proof}

\section{A cube inequality for weighted scalar curvature}\label{sec:cube}
In this section, we give a short proof of the cube inequality for weighted scalar curvature using the method of Dirac operators. See also \cite{BiCube} for a proof using dimension decent.
\begin{definition}\label{def:weightedSc}
	Let $(M,g)$ be a Riemannian manifold, and $f\in C^\infty(M)$. For any $\mu$, we define the weighted scalar curvature with weight $f$ and scale $\mu$ by
	$$\Sc_{\mu,f}(g)=\Sc(g)-2\Delta_g f-\mu|df|^2.$$
\end{definition}
\begin{theorem}\label{thm:weightedCube}
	Let $I^n=[0,1]^n$ be the $n$-cube, and $g$ a smooth Riemannian metric on $I^n$. Denote by $\ell_i$ the distance of the $i$th pair of opposite faces of $I^n$ with respect to $g$. Suppose that $\mu>\frac{n-1}{n}$. If
	$$\Sc_{\mu,f}(g)\geq \kappa >0,$$ 
	then
	$$\sum_{i=1}^n\frac{1}{\ell_i^2}\geq \frac{n\mu-n+1}{(n-1)\mu-n+2}\cdot\frac{\kappa}{4\pi^2}=
	\frac{\kappa n}{4\pi^2(n-1)}\cdot \frac{\mu-\frac{n-1}{n}}{\mu-\frac{n-1}{n}+\frac{1}{n(n-1)}}
	.$$
\end{theorem}
\begin{proof}
	Suppose otherwise that 
	$$\sum_{i=1}^n\frac{1}{\ell_i^2}< \frac{n\mu-n+1}{(n-1)\mu-n+2}\cdot\frac{\kappa}{4\pi^2}.$$
	Since the inequality is strict, there exists $\varepsilon>0$ such that
	\begin{equation}
		\frac{n\mu-n+1}{(n-1)\mu-n+2}\cdot\frac{\kappa}{4}-\sum_{i=1}^n\frac{\pi^2}{4(\ell_i/2-\varepsilon)^2}>\varepsilon.
	\end{equation}
	
	We follow the same construction in \cite{WXYCube}. We first extend the metric smoothly to $\R^n$, which we still denote by $g$, such that $g$ is equal to the flat Euclidean metric outside a compact set. In particular, we have 
	$$\Sc(g)\geq -C_1\textup{ on }(\R^n,g).$$
	 Moreover, the extension expands the metric outside the cube, so that there exists $n$ smooth functions $z_i$, such that
	\begin{itemize}
		\item $\|\nabla z_i\|\leq 1,$
		\item $(z_1,\ldots,z_n)\colon (\R^n,g)\to \R^n$ is proper, and
		\item if $|z_i(x)|\leq \ell_i/2-\varepsilon$ for all $i$, then $x$ lies in the cube; equivalently, if $x$ is not in the cube, then $|z_j(x)|> \ell_i/2-\varepsilon$ for some $j\in\{1,\ldots,n\}$.
	\end{itemize}
	We also extend the weight function $f$ to a compactly supported function on $(\R^n,g)$, which we still denote by $f$. In particular, there is $C_2>0$ such that
	$$\Sc_{\mu,f}(g)\geq -C_2\textup{ on }(\R^n,g).$$
	
	Now we apply the construction in \cite{WXYCube}. Given $\varepsilon>0$ as above, for any $\varepsilon_1>0$, we choose smooth functions $\xi_i\colon \R^2\to\R$ such that
	\begin{enumerate}
		\item $\displaystyle\xi_i(x,y)=\begin{cases}
			y^2+\frac{\pi^2}{4(\ell_i/2-\varepsilon)^2},&\textup{ if }|x|\leq \ell_i/2-\varepsilon-\varepsilon_1\\
			\varepsilon,&\textup{ if }|x|\geq \ell_i/2-\varepsilon.
		\end{cases}$
		\item $\displaystyle 0\leq\xi_i(x,y)\leq y^2+\frac{\pi^2}{4(\ell_i/2-\varepsilon)^2}.$
	\end{enumerate}
	Starting from the positive function $
		y^2+\frac{\pi^2}{4(\ell_i/2-\varepsilon)^2}$, we multiply it with a cut-off function for the band $\{|x|\leq \ell_i/2-\varepsilon-\varepsilon_1\}$, and then add extra $\varepsilon$ outside the band $\{|x|\geq \ell_i/2-\varepsilon\}$.
	
	For each $i$, there is uniquely a smooth function $f_i$ such that
	\begin{equation}
		\begin{cases}
			f'(x)=\xi_i(x,f(x))\\
			f(0)=0.
		\end{cases}
	\end{equation}
	To summarize, the functions $f_i$ satisfies the following.
	\begin{itemize}
		\item [-] $f_i\colon \R\to \R$ is non-decreasing.
		\item [-] $\displaystyle 
		f_i'\leq  f_i^2+\frac{\pi^2}{4(\ell_i/2-\varepsilon)^2}$
		\item [-] $\displaystyle f_i(x)=\frac{\pi}{2(\ell_i/2-\varepsilon)}\tan\big(
		\frac{\pi x}{2(\ell_i/2-\varepsilon)}\big)$
		if $|x|\leq \ell_i/2-\varepsilon-\varepsilon_1$. 
		\item [-] $\displaystyle|f_i(x)|\geq M_i\coloneqq \frac{\pi}{2(\ell_i/2-\varepsilon)}\tan\big(
		\frac{\pi(\ell_i/2-\varepsilon-\varepsilon_1)}{2(\ell_i/2-\varepsilon)}\big)$, if $|x|\geq \ell_i/2-\varepsilon-\varepsilon_1$.
        \item [-] $f'(x)=\varepsilon$ if $|x|\geq \ell_i/2-\varepsilon$.
	\end{itemize}
	In particular, $M_i\to+\infty$ as $\varepsilon_1\to 0$.

	Let $T\R^n$ be the tangent bundle of $(\R^n,g)$, and $\mathbb E^n$ a trivial flat rank-$n$ bundle over $(\R^n,g)$. Let $S=S(T\R^n\oplus \mathbb E^n)$ be the spinor bundle of $T\R^n\oplus \mathbb E^n$. Since the rank of $T\R^n\oplus \mathbb E^n$ is $2n$, $S$ is naturally graded with grading operator $\mathscr E$. The bundle $S$ is equipped with a Clifford action $c$ of $T\R^n\oplus \mathbb E^n$. We denote by $\{V_i\}_{i=1,\ldots,n}$ the basis of sections of $\mathbb E^n$, where each $V_i$ is understood as a unit-length flat section. Let $\nabla$ be the spinorial connection on $S$.
	
	Define $\psi_i=f_i(z_i)$. We consider the Callias-type operator
	\begin{equation}
		B=D+\sum_{i=1}^n\psi_i \mathscr Ec(V_i)=\sum_{i=1}^n c(e_i)\nabla_{e_i}+\sum_{i=1}^n\psi_i \mathscr Ec(V_i)
	\end{equation}
	acting on $S$, where $\{e_i\}_{i=1,\ldots,n}$ is any local orthonormal frame. For any compactly supported section $\sigma$ of $S$, we have
	\begin{equation}\label{eq:B=}
\begin{split}
			\int_{\R^n}|B\sigma|^2=&~\int_{\R^n}\Big(|D\sigma|^2+
		\sum_{i=1}^n\langle \mathscr Ec(\nabla\psi_i)c(V)\sigma,\sigma\rangle+
		\sum_{i=1}^n\psi_i^2|\sigma|^2\Big)\\
		\geq &~\int_{\R^n}\Big(|D\sigma|^2+
		\sum_{i=1}^n\big(\psi_i^2-|\nabla\psi_i|\big)|\sigma|^2\Big)
\end{split}
	\end{equation}
	Now we apply the Lichnerowicz formula
	\begin{equation}\label{eq:Lichnerowicz}
		\int_{\R^n}|D\sigma|^2=\int_{\R^n}\Big(|\nabla\sigma|^2+\frac{\Sc(g)}{4}|\sigma|^2\Big).
	\end{equation}
	Using the function $f$, we define a weighted connection on $S$:
	\begin{equation}
		\nabla^f_X\sigma=\nabla_X\sigma-\frac 1 2 \langle X,\nabla f\rangle\sigma.
	\end{equation}
	Direct computation and integration by parts gives
	\begin{equation}\label{eq:connectionf}
		\int_{\R^n}|\nabla^f\sigma|^2=\int_{\R^n}|\nabla\sigma|^2+\int_{\R^n}\frac 1 4\Big(
		|\nabla f|^2+2\Delta f
		\Big)|\sigma|^2.
	\end{equation}
	Combine with \eqref{eq:Lichnerowicz}, we get
	\begin{equation}
\begin{split}
			\int_{\R^n}|D\sigma|^2=&~\int_{\R^n}|\nabla^f\sigma|^2+\frac 1 4\int_{\R^n}\Sc_{1,f}(g)|\sigma|^2\\
		=&~\int_{\R^n}|\nabla^f\sigma|^2+\frac 1 4\int_{\R^n}\Sc_{\mu,f}(g)|\sigma|^2+\frac 1 4\int_{\R^n}(\mu-1)|df|^2|\sigma|^2.
\end{split}
	\end{equation}
	
	The Dirac operator associate to $\nabla^f$ is 
	\begin{equation}
		\sum_{i=1}^n c(e_i)\nabla^f_{e_i}=D-\frac 1 2c(\nabla f).
	\end{equation}
	Therefore, by the Cauchy--Schwarz inequality,
	\begin{equation}
		|\nabla^f\sigma|^2\geq \frac 1 n\Big|D\sigma-\frac 1 2c(\nabla f)\sigma\Big|^2.
	\end{equation}
	Therefore,
\begin{equation*}
	\int_{\R^n}|D\sigma|^2\geq\frac 1 4\int_{\R^n}\Sc_{\mu,f}(g)|\sigma|^2+ \int_{\R^n}\Big(\frac 1 n\Big|D\sigma-\frac 1 2c(\nabla f)\sigma\Big|^2+\frac 1 4(\mu-1)|df|^2|\sigma|^2\Big).
\end{equation*}
The last term above is expanded as
\begin{align*}
	&~\frac 1 n\Big|D\sigma-\frac 1 2c(\nabla f)\sigma\Big|^2+\frac 1 4(\mu-1)|df|^2|\sigma|^2\\
	=&~\frac 1 n|D\sigma|^2-\frac 1n \textup{Re}\langle D\sigma,c(\nabla f)\sigma\rangle+\frac{n(\mu-1)+1}{4n}|df|^2|\sigma|^2\\
	\geq &~\frac 1 n|D\sigma|^2-\frac{1}{n(n(\mu-1)+1)}|D\sigma|^2=\frac{\mu-1}{1+n(\mu-1)}|D\sigma|^2,
\end{align*}
where the last step follows from completing a square. In particular, the condition that $\mu>\frac{n-1}{n}$ guarantees that $n(\mu-1)+1>0$. 

Therefore, we obtain
\begin{equation}
	\Big(1-\frac{\mu-1}{1+n(\mu-1)}\Big)\int_{\R^n}|D\sigma|^2\geq\frac 1 4\int_{\R^n}\Sc_{\mu,f}(g)|\sigma|^2.
\end{equation}
Equivalently, we obtain a weighted Lichnerowicz formula
\begin{equation}
	\int_{\R^n}|D\sigma|^2\geq\frac{n\mu-n+1}{(n-1)\mu-n+2}\cdot \frac 1 4\int_{\R^n}\Sc_{\mu,f}(g)|\sigma|^2.
\end{equation}

Combine with \eqref{eq:B=}, we have
\begin{equation}
	\int_{\R^n}|B\sigma|^2\geq \int_{\R^n}\Big(\frac{n\mu-n+1}{(n-1)\mu-n+2}\cdot \frac{\Sc_{\mu,f}(g)}{4}+\sum_{i=1}^n\big(\psi_i^2-|\nabla\psi_i|\big)\Big)|\sigma|^2
\end{equation}

We now show that the quantity
$$\frac{n\mu-n+1}{(n-1)\mu-n+2}\frac{\Sc_{\mu,f}(g)}{4}+\sum_{i=1}^n\big(\psi_i^2-|\nabla\psi_i|\big)$$
 is strictly uniformly positive. Since $\psi_i=f_i(z_i)$, $|\nabla z_i|\leq 1$, and $f_i'\geq 0$, we have 
 $$\psi_i^2-|\nabla\psi_i|\geq f_i(z_i)^2-f_i'(z_i)$$
\begin{itemize}
	\item Suppose that $x\in\R^n$ lies inside the cube. Then we have $\Sc_{\mu,f}(g)\geq \kappa$. By construction,
	\begin{align*}
		&~ \frac{n\mu-n+1}{(n-1)\mu-n+2}\frac{\Sc_{\mu,f}(g)}{4}+\sum_{i=1}^n\big(f_i(z_i)^2-f_i'(z_i)\big)\\
		\geq &~ \frac{n\mu-n+1}{(n-1)\mu-n+2}\cdot \frac{\kappa}{4}-\sum_{i=1}^n\frac{\pi^2}{4(\ell_i/2-\varepsilon)^2}>\varepsilon.
	\end{align*}
	\item Suppose that $x\in \R^n$ lies outside the cube. Then there exists one index $j$ such that $|z_j(x)|\geq \ell_j/2-\varepsilon$. We have $\Sc_{\mu,f}(g)\geq -C_2$, and 
	$$f_i(z_i)^2-f_i'(z_i)\geq -\frac{\pi^2}{4(\ell_i/2-\varepsilon)^2}\textup{ for any }i\ne j.$$
	Therefore,
	\begin{align*}
		&~ \frac{n\mu-n+1}{(n-1)\mu-n+2}\frac{\Sc_{\mu,f}(g)}{4}+\sum_{i=1}^n\big(f_i(z_i)^2-f_i'(z_i)\big)\\
		\geq &~ \frac{n\mu-n+1}{(n-1)\mu-n+2}\cdot\frac{-C_2}{4}-\sum_{i\ne j}\frac{\pi^2}{4(\ell_i/2-\varepsilon)^2}-\varepsilon+M^2.
	\end{align*}
	Here $M\to+\infty$ as $\varepsilon_1\to 0$, while the other terms are all independent of $\varepsilon_1$. Therefore by choosing $\varepsilon_1>0$ small enough, the above quantity is $\geq 1$ outside the cube.
\end{itemize}

To summarize, we conclude that $B$ is invertible. However, by the index computation in \cite[Proof of Theorem 1.1]{WXYCube}, the Fredholm index of $B$ is equal to $1$. This leads to a contradiction and finishes the proof.
\end{proof}

We remark that the upper bound in the conclusion of Theorem \ref{thm:weightedCube} is sharp; see the example at the end of \cite{BiCube}.
\section{Proof of the main result}\label{sec:proof}
In this section, we prove Theorem \ref{thm:main} using the method of conformal blow-up and Theorem \ref{thm:weightedCube}. We show that after conformal blow up, the manifold has uniformly positive weighted scalar curvature but contains arbitrarily large cubes. 

Indeed, we prove a stronger result that the negative part of the scalar curvature tends to infinity quadratically in $r$ as approaching the tip.
\begin{theorem}\label{thm:quadratic}
	Let $U\subset\R^{n-1}$ be an open set and $h$ a Riemannian metric on $U$. Let $$g_b=dr^2+r^{2b}h$$
	be the horn metric on $(0,\varepsilon)\times U$. Suppose that 
	$$2n^{-1}<b<1.$$
	Let $g$ be a Riemannian metric on $(0,\varepsilon)\times U$ that is $C^0$-equivalent to $g_b$. Then there exists $A>0$ such that
	$$\liminf_{r\to 0}\inf_{x\in U}r^2\Sc(g)_{r,x}\leq -A.$$
\end{theorem}
\begin{proof}
	We fix a compact set $Q \subset U$ that is diffeomorphic to an $(n-1)$ cube. Doubling a small neighborhood of $Q$, we obtain a closed Riemannian manifold $(N^{n-1},\hat h)$ such that $\hat h=h$ near $Q$. Let $\chi$ be a smooth non-negative cut-off function on $N$ such that $\chi\equiv 1$ near $Q$, and $\chi\equiv 0$ slightly away from $Q$. We define Riemannian metrics
	$$\hat g_b=dr^2+r^{2b}\hat h\qquad \textup{on}\qquad (0,\varepsilon)\times N$$
	as the model horn metric on $(0,\varepsilon)\times N$, and
	$$\hat g=\chi g+(1-\chi)\hat g_b\qquad \textup{on}\qquad (0,\varepsilon)\times N,$$
	which is $C^0$-equivalent to $\hat g_b$.
	
	By Proposition \ref{prop:blowupFunction}, for any 
	$$1-b(n-1)<\tau<0,$$
	there exists a smooth function $u\in C^\infty((0,\varepsilon)\times N)$ such that
	\begin{equation}
		-\Delta_{\hat g} u\asymp r^{\tau-2}\qquad \textup{and}\qquad u\asymp r^{\tau}.
	\end{equation}

	Fix $\varepsilon_1>0$ so that $u>0$ on $(0,\varepsilon_1)\times N$. Consider the conformal metric
	\begin{equation}
		\widetilde g=u^{-2/\tau}\hat g\textup{ on }(0,\varepsilon_1)\times N
	\end{equation}
	Let us compute the weighted scalar curvature of $\widetilde g$ with weight
	\begin{equation}
		f=\frac{n-2}{\tau}\log u.
	\end{equation}
	
	The scalar curvature under conformal metric is given by
	$$\Sc(\widetilde g)
	=u^{2/\tau}\left(\Sc(\hat g)
	+\frac{2(n-1)}{\tau}\Delta_{\hat g}\log u
	-\frac{(n-1)(n-2)}{\tau^2}|d\log u|_{\hat g}^2
	\right).$$
	Using
	$$
	\Delta_{\hat g}\log u
	=\frac{\Delta_{\hat g}u}{u}-\frac{|du|_{\hat g}^2}{u^2},
	\qquad
	|d\log u|_{\hat g}^2=\frac{|du|_{\hat g}^2}{u^2},
	$$
	we obtain
	$$\Sc(\widetilde g)
	=u^{2/\tau}\left(
	\Sc(\hat g)
	+\frac{2(n-1)}{\tau}\frac{\Delta_{\hat g}u}{u}
	-\frac{(n-1)(2\tau+n-2)}{\tau^2}\frac{|du|_{\hat g}^2}{u^2}
	\right).$$
	
	The conformal transformation of the Laplacian and $f=\frac{n-2}{\tau}\log u$ give
	\begin{align*}
		\Delta_{\widetilde g}f
		&=u^{2/\tau}\left(
		\Delta_{\hat g}f
		-\frac{n-2}{\tau}\langle d\log u,df\rangle_{\hat g}
		\right)\\
		&=u^{2/\tau}\left(
		\frac{n-2}{\tau}\frac{\Delta_{\hat g}u}{u}
		-\frac{n-2}{\tau}\left(1+\frac{n-2}{\tau}\right)
		\frac{|du|_{\hat g}^2}{u^2}
		\right).
	\end{align*}
	
	The gradient under conformal metric is
	$$
	|df|_{\widetilde g}^2
	=u^{2/\tau}(\frac{n-2}{\tau})^2\frac{|du|_{\hat g}^2}{u^2}.$$
	
	Collecting all the terms, we obtain
\begin{equation}
	\Sc_{\mu,f}(\widetilde g)=u^{2/\tau}\Big(\Sc(\hat g)+\frac{2}{\tau}\frac{\Delta_{\hat g} u}{u}+B\frac{|du|^2_{\hat g}}{u^2}\Big),
\end{equation}
where
\begin{equation}
	B=-\mu(\frac{n-2}{\tau})^2
	+\frac{2(\tau+n-2)}{\tau}\cdot \frac{n-2}{\tau}
	-\frac{(n-1)(2\tau+n-2)}{\tau^2}.
\end{equation}

Thus $B=0$ exactly when
\begin{equation}
	\mu=\frac{(n-2)(n-3)-2\tau}{(n-2)^2}.
\end{equation}
Direct computation gives
\begin{equation}
	\mu=\frac{n-1}{n}+\frac{2}{(n-2)^2}\Big(-\frac{n-2}{n}-\tau\Big).
\end{equation}
By assumption that $b>2/n$,
\begin{equation}
	1-b(n-1)<-\frac{n-2}{n}<0.
\end{equation}
Therefore, if we take $\tau$ sufficiently close to $1-b(n-1)$, or more precisely,
\begin{equation}
	1-b(n-1)<\tau<-\frac{n-2}{n},
\end{equation}
then we have
\begin{equation}
	\mu=\frac{n-1}{n}+\frac{2}{(n-2)^2}\Big(-\frac{n-2}{n}-\tau\Big)>\frac{n-1}{n}.
\end{equation}

We now fix the choices of $\tau$ and $\mu$. In this case,
\begin{equation}\label{eqn: weighted-sc}
	\begin{split}
		\Sc_{\mu,f}(\widetilde g)=&~u^{2/\tau}\Big(\Sc(\hat g)+\frac{2}{\tau}\frac{\Delta_{\hat g} u}{u}\Big)=u^{2/\tau}\Big(\Sc(\hat g)+\frac{2}{|\tau|}\frac{-\Delta_{\hat g} u}{u}\Big).
	\end{split}		
\end{equation}
By Proposition \ref{prop:blowupFunction}, there exist $A>0$ and $r_0\in(0,\varepsilon_1)$ such that
\begin{equation}\label{eqn: estimate1}
r^2\cdot \frac{2}{|\tau|}\frac{-\Delta_{\hat g} u}{u}\geq 2A \quad \text{ on }  (0, r_0)\times Q.
\end{equation}

Assume otherwise that
	$$\liminf_{r\to 0}\inf_{x\in U}r^2\Sc(g)_{r,x}> -A.$$
Decreasing $r_0$ if necessary, we have 
\begin{equation}\label{eqn: estimate2}
r^2 \Sc(g)_{r,x} \geq -A \quad  \text{on }  (0, r_0) \times Q.
\end{equation}
Then again by Proposition \ref{prop:blowupFunction}, there exists $c>0$ such that on $(0,  r_0)\times Q$, $u^{2/\tau} \geq c r^2$. Because $\hat{g} = g$ there, \eqref{eqn: weighted-sc}, \eqref{eqn: estimate1} and \eqref{eqn: estimate2} give
$$\Sc_{\mu,f}(\widetilde g)_{r,x}\geq c r^2\Big(\Sc(\hat g)_{r,x}+\frac{2}{|\tau|}\frac{-\Delta_{\hat g} u}{u}\Big)\geq cA.$$
Therefore, for this $r_0$, we have
\begin{equation}
	\Sc_{\mu,f}(\widetilde g)\geq cA>0\qquad\textup{on }(0,r_0)\times Q.
\end{equation}

By construction of $\widetilde{g}$ and Proposition \ref{prop:blowupFunction}, $\widetilde g$ is $C^0$-equivalent to 
	$$r^{-2}\hat g_b=r^{-2}dr^2+r^{-2+2b}\hat h.$$
Note that for small $\delta>0$, the $r^{-2}\hat g_b$-distance between the leafs $\{\sqrt \delta\}\times N$ and $\{\delta\}\times N$ is 
$$\int_{\delta}^{\sqrt{\delta}}r^{-1}dr=\frac 1 2|\log\delta|,$$
which tends to infinity as $\delta\to 0$. Therefore, we consider the cube
$$([\delta,\sqrt\delta]\times Q,\widetilde g).$$
This cube has uniformly positive weighted scalar curvature for the scale $\mu$ and the weight function $f$ as above. However, since $\widetilde g$ is $C^0$-equivalent to $r^{-2}\hat g_b$, the distance of the opposite pairs of faces is
\begin{itemize}
	\item either $\gtrsim \delta^{-(1-b)/2}$ for opposite faces from $Q$,
	\item or $\gtrsim |\log\delta|$ for $\{\sqrt \delta\}\times Q$ and $\{\delta\}\times Q$.
\end{itemize}
All tend to infinity as $\delta\to 0$. This contradicts to the cube inequality for weighted scalar curvature in Theorem \ref{thm:weightedCube} and finishes the proof.
\end{proof}
\bibliographystyle{plain}
\bibliography{ref.bib}

\end{document}